\documentclass[a4paper,reqno]{amsart}

\usepackage[T1]{fontenc}
\usepackage{lmodern,amsmath,amssymb}
\usepackage{microtype,needspace,enumitem,xcolor}
\usepackage[normalem]{ulem}
\usepackage[margin=30mm]{geometry}
\usepackage[bookmarksnumbered,pagebackref,colorlinks,linkcolor=red,
            citecolor=violet,urlcolor=black]{hyperref}
            \usepackage{tikz-cd}
\hypersetup{pdftitle={Simple-minded systems over self-injective biserial algebras}}
\renewcommand*{\backref}[1]{}
\renewcommand*{\backrefalt}[4]{%
  \ifcase#1\or Cited on page~#2.\else Cited on pages~#2.\fi}

\newtheorem{theorem}{Theorem}[section]
\newtheorem{proposition}[theorem]{Proposition}
\newtheorem{lemma}[theorem]{Lemma}
\newtheorem{corollary}[theorem]{Corollary}
\theoremstyle{definition}
\newtheorem{definition}[theorem]{Definition}
\newtheorem{example}[theorem]{Example}
\newtheorem{question}[theorem]{Question}

\makeatletter
\@for\statement@env:=theorem,proposition,lemma,corollary,definition,example,question,proof\do{%
  \AddToHook{env/\statement@env/after}{\@doendpe}%
}
\makeatother

\numberwithin{equation}{section}
\setlist[enumerate,1]{label=\textup{(\arabic*)},leftmargin=3.4em,
                      topsep=3pt,itemsep=1pt,parsep=0pt}
\allowdisplaybreaks[1]
\newcommand{\cS}{\mathcal S}
\newcommand{\cF}{\mathcal F}
\newcommand{\sHom}{\underline{\operatorname{Hom}}}
\newcommand{\sEnd}{\underline{\operatorname{End}}}
\newcommand{\stmod}{\mathop{\underline{\mathrm{mod}}}\nolimits}
\newcommand{\modA}{\operatorname{mod}\! A}
\DeclareMathOperator{\Hom}{Hom}
\DeclareMathOperator{\End}{End}
\DeclareMathOperator{\Ext}{Ext}
\DeclareMathOperator{\rad}{rad}
\DeclareMathOperator{\soc}{soc}
\DeclareMathOperator{\GL}{GL}

\title{Simple-minded systems over self-injective biserial algebras}
\author[Pengyun Chen]{Pengyun Chen$^a$}
\author[Bohan Xing]{Bohan Xing$^{a,*}$}
\author[Zhen Zhang]{Zhen Zhang$^b$}
\date{version of \today}
\thanks{$^a$Pengyun Chen and Bohan Xing, School of Mathematical Sciences, Laboratory of Mathematics and Complex Systems, Beijing Normal University, Beijing 100875, P. R. China.}
\thanks{$^b$Zhen Zhang, Faculty of Arts and Sciences, Beijing Normal University, Zhuhai 519087, P. R. China.}
\thanks{E-mail addresses: \href{mailto:pychen@mail.bnu.edu.cn}{pychen@mail.bnu.edu.cn} (P.~Chen);
    \href{mailto:bhxing@mail.bnu.edu.cn}{bhxing@mail.bnu.edu.cn} (B.~Xing);\newline
    \href{mailto:zhangzhen@bnu.edu.cn}{zhangzhen@bnu.edu.cn} (Z.~Zhang).}
\thanks{$^*$Corresponding author.}
\hypersetup{pdfauthor={Pengyun Chen, Bohan Xing, and Zhen Zhang}}

\begin{document}

\begin{abstract}
Simple-minded systems were introduced by Koenig and Liu to study the images of nonprojective simple modules under stable equivalences. In this paper, we give two characterizations of simple-minded systems over self-injective algebras, one in terms of syzygies and the Nakayama functor, and the other in terms of the dimensions of stable Hom-spaces. As applications, we prove that over a split self-injective biserial algebra, every finite weakly simple-minded system is simple-minded, and every simple-minded system has the same cardinality as the set of isomorphism classes of nonprojective simple modules. We also give an example of a four-dimensional string algebra showing that a finite weakly simple-minded system need not be simple-minded, even when it satisfies the dimension bound in our characterization.
\end{abstract}

\maketitle

\section{Introduction}\label{sec:intro}

Simple-minded systems were introduced by Koenig and Liu to describe the images of nonprojective simple modules under stable equivalences (see \cite[Theorem~3.2]{KL}).
For a self-injective algebra $A$, they are the orthogonal systems in $\stmod A$ which generate the category by extensions.
Koenig and Liu also considered the weaker generation condition that every nonzero object of $\stmod A$ admits a nonzero map to a member of the system.
An orthogonal system satisfying this condition is called a weakly simple-minded system (see Definition~\ref{def:sms}).
Every simple-minded system is weakly simple-minded and has finite cardinality by \cite[Remark~5.4 and Proposition~2.7(4)]{KL}.

Koenig and Liu posed the following two questions (see also \cite[Subsection~4.1]{CX}).
Here $n(A)$ denotes the number of isomorphism classes of nonprojective simple $A$-modules.

\begin{question}[{\cite[Remark~5.4]{KL}}]\label{ques:weak}
Is every weakly simple-minded system a simple-minded system?
\end{question}

\begin{question}[{\cite[Question~6.1]{KL}}]\label{ques:cardinality}
Does every simple-minded system over $A$ have cardinality $n(A)$?
\end{question}

The answer to Question~\ref{ques:weak} is affirmative for representation-finite self-injective algebras by \cite[Theorem~5.6]{KL}.
In general, it is negative: in \cite{Z24}, Zhang constructed infinite weakly simple-minded systems over a $2$-domestic Brauer graph algebra which are not simple-minded.
This led to the conjecture that every finite weakly simple-minded system over a self-injective algebra is simple-minded (\cite[Conjecture~5.18]{ZI}).
Zhang proved it for $2$-domestic Brauer graph algebras in \cite[Corollary~5.17]{ZI}, and more generally for domestic Brauer graph algebras in \cite[Corollary~3.5]{ZII}.
In fact, over a domestic Brauer graph algebra, the simple-minded systems are precisely the maximal orthogonal systems which meet every Euclidean component of the stable Auslander--Reiten quiver \cite[Corollary~3.4]{ZII}.

Question~\ref{ques:cardinality} is closely related to the Auslander--Reiten conjecture, which asserts that stably equivalent Artin algebras have the same number of isomorphism classes of nonprojective simple modules.
Indeed, a positive answer for $A$ implies the conjecture for all algebras stably equivalent to $A$ by \cite[Theorem~3.2]{KL}; see the discussion in \cite[Subsection~4.1]{CX}.
The cardinality question has a positive answer for Nakayama algebras \cite[Proposition~6.2]{KL}, representation-finite self-injective algebras \cite[Section~4]{CKL}, and domestic Brauer graph algebras \cite{ZI,ZII}.
For quadratic monomial algebras, both questions have positive answers by \cite[Corollary~4.10]{CX}.

\medskip

Throughout this paper, all algebras and modules are finite-dimensional over a field $k$.
Note that some of the results cited above were proved over an algebraically closed field, but our main results do not require this assumption.
Unless otherwise stated, we assume that $A$ is indecomposable and non-semisimple.
For the two questions above, one may consider the non-semisimple blocks separately.

We prove Zhang's conjecture and answer Question~\ref{ques:cardinality} for split self-injective biserial algebras.
Recall that an algebra $A$ is \emph{split} over $k$ if $A/\rad A$ is a product of full matrix algebras over $k$.

\begin{theorem}[see Theorems~\ref{thm:main} and~\ref{thm:cardinality}]\label{thm:intro}
Let $A$ be a split self-injective biserial algebra and $\cS$ an orthogonal system in $\stmod A$.
\begin{enumerate}
    \item The system $\cS$ is simple-minded if and only if it is finite and weakly simple-minded.
    \item If $\cS$ is simple-minded, then $|\cS|=n(A)$.
\end{enumerate}
\end{theorem}

In particular, both assertions hold for Brauer graph algebras over an algebraically closed field, without assuming domesticity.
The second assertion gives the Auslander--Reiten conjecture for algebras stably equivalent to a split self-injective biserial algebra (Corollary~\ref{prop:ar-conjecture}).

We first establish two criteria for simple-minded systems over self-injective algebras.
For domestic Brauer graph algebras, \cite[Theorem~3.13]{Znote} gives a criterion involving syzygies and the existence of a nonperiodic member.
Here a member $S$ is nonperiodic if $\Omega^n S\not\cong S$ for all $n\geq1$.
For arbitrary self-injective algebras over an algebraically closed field, \cite[Theorem~3.7]{Znote} gives a sufficient condition involving cosyzygies, weak generation and an additional vanishing condition.
We obtain an equivalence without the latter condition (condition~(3.4) in \cite{Znote}).

Let $\cF(\cS)$ denote the extension closure of an orthogonal system $\cS$ in $\stmod A$.
We say that $\cS$ is Nakayama-stable if the Nakayama functor permutes its members up to isomorphism.

\begin{theorem}[see Theorem~\ref{thm:shift} and Lemma~\ref{lem:jin}]\label{thm:intro-shift}
Let $A$ be a self-injective algebra and $\cS$ a nonempty orthogonal system in $\stmod A$.
The following conditions are equivalent.
\begin{enumerate}
    \item $\cS$ is simple-minded.
    \item $\cS$ is finite and Nakayama-stable, and $\Omega\cS\subseteq\cF(\cS)$.
    \item $\cS$ is finite and weakly simple-minded, and $\Omega\cS\subseteq\cF(\cS)$.
\end{enumerate}
The three conditions remain equivalent if we replace $\Omega$ by $\Omega^{-1}$ in (2) and (3).
\end{theorem}
Note that the Nakayama-stability condition in (2) is automatic if $A$ is symmetric.

\medskip

Our second criterion involves the dimensions of stable Hom-spaces.
For an orthogonal system \(\cS\), put \(D_S=\sEnd_A(S)\) for each \(S\in\cS\).
In Proposition~\ref{prop:obstruction}, we show that if a finite weakly simple-minded system \(\cS\) is not simple-minded, then there is an \(S\in\cS\) and a family of indecomposable modules \(X\) of arbitrarily large dimension such that
\[
    \dim_{D_S}\sHom_A(X,S)=1, \qquad
    \sHom_A(X,S')=0\quad(S'\in\cS\setminus\{S\}).
\]
Using this result, we obtain the following characterization of simple-minded systems.

\begin{theorem}[see Theorem~\ref{thm:quantitative}]\label{thm:intro-quantitative}
    Let \(A\) be a self-injective algebra and \(\cS\) a nonempty orthogonal system in \(\stmod A\).
    The following conditions are equivalent.
    \begin{enumerate}
        \item \(\cS\) is simple-minded.
        \item There exists \(c>0\) such that, for every nonzero projective-free \(A\)-module \(X\), there is some \(S\in\cS\) with
        \[
            \dim_{D_S}\sHom_A(X,S)\geq c\dim_k X.
        \]
        \item For projective-free \(A\)-modules \(X\) satisfying
        \[
            \dim_{D_S}\sHom_A(X,S)\leq 1\qquad(S\in\cS),
        \]
        there is a uniform bound on \(\dim_k X\).
    \end{enumerate}
\end{theorem}

We note that the assumption of self-injectivity in Theorems~\ref{thm:intro} and~\ref{thm:intro-quantitative} is essential. In Example~\ref{ex:string}, we give a four-dimensional string algebra admitting a finite weakly simple-minded system which satisfies condition (2) of Theorem~\ref{thm:intro-quantitative} but is not simple-minded.

Table~\ref{tab:generation} summarizes the two generation conditions in terms of stable Hom-spaces.
The conditions are to hold for every nonzero projective-free module \(X\), with a constant \(c>0\) independent of \(X\).

\begin{table}[!ht]
    \caption{Weak generation and generation by extensions.}\label{tab:generation}
    \centering
    \renewcommand{\arraystretch}{1.2}
    \begin{tabular}{l@{\qquad}|@{\qquad}l}
        Property of \(\cS\) & Condition for some \(S\in\cS\)\\ \hline
        Weakly simple-minded & \(\dim_{D_S}\sHom_A(X,S)>0\)\\
        Simple-minded & \(\dim_{D_S}\sHom_A(X,S)\geq c\dim_k X\)
    \end{tabular}
\end{table}

In view of Theorem~\ref{thm:intro-quantitative}, to prove Theorem~\ref{thm:intro}(1) it suffices to obtain the estimate in the second row of Table~\ref{tab:generation} from the first when $\cS$ is finite.
We first reduce to the case of a basic self-injective algebra $A$ over an algebraically closed field $k$.
In Proposition~\ref{prop:biserial}, we show that such an algebra is biserial if and only if it is stably biserial.
Both conditions are equivalent to $A/\soc A$ being a string algebra.
We can therefore use the structure of string and band modules to prove the required estimate.

In the proof of Theorem~\ref{thm:intro}(2), we use Theorem~\ref{thm:intro-quantitative}(3) to show that no member of a simple-minded system can be a band module.
By counting the endpoints of the strings corresponding to the members of $\cS$, we obtain the cardinality formula $|\cS|=n(A)$.

\medskip
\noindent\textbf{Organization of the paper.}
Section~\ref{sec:prelim} recalls some properties of orthogonal systems in stable module categories, including the Nakayama-stability of weakly simple-minded systems.
In Section~\ref{sec:criterion}, we use successive left approximations to prove Theorems~\ref{thm:intro-shift} and~\ref{thm:intro-quantitative}.
In Section~\ref{sec:biserial}, we reduce the proof of the dimension estimate to the case of an algebraically closed field and prove Proposition~\ref{prop:biserial}.
We establish the estimate for string and band modules in Section~\ref{sec:words} and deduce Theorem~\ref{thm:intro}(1).
Finally, in Section~\ref{sec:cardinality}, we prove Theorem~\ref{thm:intro}(2) and deduce Corollary~\ref{prop:ar-conjecture} on the Auslander--Reiten conjecture.

\medskip
\noindent\textbf{Acknowledgments.}
This project was supported by the National Natural Science Foundation of China (Grant No.~12301044).

\medskip
\noindent\textbf{Use of AI.}
We gratefully acknowledge the assistance of GPT-6.2 Astra, which provided helpful feedback on the proofs and presentation of some of our results, including Theorems~\ref{thm:intro-shift} and~\ref{thm:intro-quantitative}.
This assistance enabled us to complete our work on Brauer graph algebras and subsequently to extend the results to self-injective biserial algebras.
We also used GPT-6.2 Astra to improve the English in the manuscript.
The authors have verified all mathematical arguments and rewritten the manuscript.
They take full responsibility for its content.

\section{Preliminaries}\label{sec:prelim}

Throughout this paper, all modules are right modules unless otherwise stated.
We compose maps from right to left and multiply paths in a quiver \(Q\) from left to right.
We denote by \(Q_0\) and \(Q_1\) the sets of vertices and arrows of \(Q\), respectively.
For a bound quiver algebra \(kQ/I\), we use the same notation for a path in \(Q\) and its residue class in \(kQ/I\).
For each vertex \(v\in Q_0\), let \(e_v\) and \(S_v\) denote the corresponding primitive idempotent and simple module, respectively.

For an algebra \(A\), let \(\modA\) denote the category of finite-dimensional right \(A\)-modules.
We denote the usual \(k\)-duality by \(D=\Hom_k(-,k)\) and the Auslander--Reiten translation by \(\tau\).
For \(X\in\modA\), we write \(\rad X\) and \(\soc X\) for its radical and socle, respectively.
Note that the left and right socles of \(A\) coincide when \(A\) is self-injective.

The stable category \(\stmod A\) is the quotient of \(\modA\) by the ideal of maps factoring through projective modules.
For \(X,Y\in\modA\), we denote the space of morphisms from \(X\) to \(Y\) in \(\stmod A\) by \(\sHom_A(X,Y)\) and put \(\sEnd_A(X):=\sHom_A(X,X)\).
All subcategories considered in this section are full and closed under isomorphisms.

\subsection{Stable module categories}

We now recall some basic facts about stable module categories and prove two lemmas on projective-free modules.
For an \(A\)-module \(X\), we denote its projective cover by \(\pi_X:P(X)\to X\) and put \(\Omega X:=\ker\pi_X\).
Note that a map to \(X\) factors through a projective module if and only if it factors through \(\pi_X\).

An \(A\)-module $X$ is called \emph{projective-free} if $X$ has no nonzero projective direct summand.
By the Krull--Schmidt theorem, each object of \(\stmod A\) is represented by a projective-free module unique up to isomorphism.
We use this representative whenever taking dimensions in \(\stmod A\).

We shall use the following elementary observation, which also holds for non-self-injective algebras.

\begin{lemma}\label{lem:epi}
    Let \(X\) be projective-free and \(Y\ne 0\).
    Then every epimorphism \(f\colon X\to Y\) is nonzero in \(\stmod A\).
    In particular, for a simple module \(S\), the canonical map \(\Hom_A(X,S)\to\sHom_A(X,S)\) is an isomorphism.
\end{lemma}

\begin{proof}
    Suppose that \(f=\pi_Yg\) for some \(g:X\to P(Y)\).
    Since \(f\) is surjective, we have \(P(Y)=\operatorname{Im}g+\ker\pi_Y\).
    As \(\ker\pi_Y\subseteq\rad P(Y)\), Nakayama's lemma implies that \(g\) is surjective.
    Since \(P(Y)\) is projective, the epimorphism \(g\) splits, which contradicts the assumption that \(X\) is projective-free.
    The second assertion follows since any nonzero map to a simple module is an epimorphism.
\end{proof}

\begin{lemma}\label{lem:socle}
    Let \(A\) be a self-injective algebra.
    An \(A\)-module \(X\) is projective-free if and only if \(X\soc A=0\).
\end{lemma}

\begin{proof}
    Suppose that \(X\soc A\ne0\).
    Choose a primitive idempotent \(e\) of $A$ and \(x\in Xe\) such that \(x\soc A\ne0\).
    Consider the map \(f:eA\to X,\ f(ea)=xa\).
    This map is nonzero on the simple socle \(\soc(eA)=e\soc A\) and hence is a monomorphism.
    Since \(eA\) is injective, \(f\) splits.
    Thus \(X\) has a projective direct summand \(eA\) and is therefore not projective-free.
    The converse follows from the fact that \(eA\cdot\soc A=\soc(eA)\ne0\) for any primitive idempotent \(e\).
\end{proof}

\subsection{Orthogonal systems}

For the rest of this section \(A\) is self-injective.
The Hom-finite Krull--Schmidt category \(\stmod A\) has a triangulated structure with shift functor \(\Omega^{-1}\) (the cosyzygy functor); see \cite[Chapter~I, Theorem~2.6]{Ha}.
Recall that, up to isomorphism, the triangles come from short exact sequences in \(\modA\), and we have natural isomorphisms
\[
    \Ext_A^1(X,Y)\cong\sHom_A(X,\Omega^{-1}Y).
\]

For a set \(\cS\) of objects in \(\stmod A\), we recall the notation of Dugas \cite{Du}.
Put \(\cF_0(\cS):=\{0\}\) and, for each \(n\geq1\), let \(\cF_n(\cS)\) consist of all objects \(X\) occurring in a triangle
\[
    U\longrightarrow X\longrightarrow S\longrightarrow\Omega^{-1}U,
    \qquad U\in\cF_{n-1}(\cS),\quad S\in\cS\cup\{0\}.
\]
By \cite[Lemmas~2.1--2.3]{Du}, the extension closure of \(\cS\) is given by \(\cF(\cS):=\bigcup_{n\geq0}\cF_n(\cS)\).
Note that \(\cF(\cS)\) is closed under finite direct sums.

We use the usual notation
\[
    \begin{aligned}
        {}^\perp\cS&=\{X\in\stmod A\mid \sHom_A(X,S)=0\text{ for all }S\in\cS\},\\
        \cS^\perp&=\{X\in\stmod A\mid \sHom_A(S,X)=0\text{ for all }S\in\cS\}.
    \end{aligned}
\]
By exactness, \({}^\perp\cS={}^\perp\cF(\cS)\) and \(\cS^\perp=\cF(\cS)^\perp\).

\begin{definition}\label{def:sms}
    A set \(\cS\) of objects in \(\stmod A\) is an \emph{orthogonal system} if \(D_S:=\sEnd_A(S)\) is a division algebra for every \(S\in\cS\) and \(\sHom_A(S,S')=0\) whenever \(S,S'\in\cS\) are distinct.
    An orthogonal system \(\cS\) is called
    \begin{enumerate}
        \item a \emph{weakly simple-minded system} if \({}^\perp\cS=0\).
        \item a \emph{simple-minded system} if \(\cF(\cS)=\stmod A\).
    \end{enumerate}
\end{definition}

For the definitions above, see \cite[Definitions~2.1 and~5.3]{KL}, \cite[Definitions~2.4 and~2.5]{Du} and \cite[Section~2.1]{CLZ}.
Note that every simple-minded system is weakly simple-minded (since \({}^\perp\cS={}^\perp\cF(\cS)\)) and is finite \cite[Proposition~2.7(4)]{KL}.
We view \(\sHom_A(X,S)\) as a left \(D_S\)-space via composition.
The following properties of \(\cF_n(\cS)\) will be used frequently.

\begin{lemma}[{\cite[Lemmas~2.6 and~2.7]{Du}}]\label{lem:dugas}
    Let \(\cS\) be an orthogonal system, \(n\geq 1\), \(X\in\cF_n(\cS)\) and \(S\in\cS\).
    \begin{enumerate}
        \item If \(Y\longrightarrow X\xrightarrow{f}S\longrightarrow\Omega^{-1}Y\) is a triangle with \(f\ne 0\), then \(Y\in\cF_{n-1}(\cS)\).
        Dually, if \(S\xrightarrow{g}X\longrightarrow Z\longrightarrow\Omega^{-1}S\) is a triangle with \(g\ne 0\), then \(Z\in\cF_{n-1}(\cS)\).
        \item The subcategory \(\cF_n(\cS)\) is closed under direct summands.
    \end{enumerate}
\end{lemma}

Recall that the Nakayama functor \(\nu=-\otimes_A DA\) induces a triangle autoequivalence of \(\stmod A\), and that \(\Omega\nu\) is a Serre functor of \(\stmod A\) (cf. the remark following \cite[Definition~2.5]{Du}).
Thus we have bifunctorial isomorphisms
\begin{equation}\label{eq:serre}
    D\sHom_A(X,Y)\cong\sHom_A(Y,\Omega\nu X).
\end{equation}
In particular, \(\cS^\perp=\Omega\nu({}^\perp\cS)\), and so either of the two vanishing conditions \(\cS^\perp=0\) and \({}^\perp\cS=0\) can be used in Definition~\ref{def:sms}(1) (cf. \cite[Corollary~5.2]{KL}).

An orthogonal system \(\cS\) is called \emph{Nakayama-stable} if \(\nu\) permutes its members up to isomorphism.
We write this as \(\nu\cS=\cS\).
When \(D_S=k\) for all \(S\in\cS\), a weakly simple-minded system is the same as a \((-1)\)-Calabi--Yau configuration in the sense of \cite[Definition~5.1]{Jin}.
In this case, the lemma below is \cite[Theorem~5.3]{Jin} (with \(d=1\)).
We recall Jin's argument, which works also for arbitrary division algebras \(D_S\).

\begin{lemma}\label{lem:jin}
    Every weakly simple-minded system in \(\stmod A\) is Nakayama-stable. In particular, every simple-minded system is Nakayama-stable.
\end{lemma}

\begin{proof}
    Let \(\cS\) be weakly simple-minded.
    To prove \(\nu\cS=\cS\), it suffices to show that every nonzero map \(f:T\to\nu S\) with \(S,T\in\cS\) is an isomorphism.
    Indeed, each \(\nu S\) occurs as a target since \(\cS^\perp=0\), and each \(T\) occurs as a source since \({}^\perp(\nu\cS)=\nu({}^\perp\cS)=0\).

    Complete such a map \(f\) to a triangle
    \[
        \Omega\nu S\longrightarrow X\longrightarrow T\xrightarrow{f}\nu S.
    \]
    Then \(f\) is an isomorphism if and only if \(X\cong0\).
    Since \(\cS^\perp=0\), we need only show that \(\sHom_A(U,X)=0\) for all \(U\in\cS\).
    Applying \(\sHom_A(U,-)\) gives the exact sequence
    \[
        \begin{aligned}
            \sHom_A(U,\Omega T)&\xrightarrow{(\Omega f)_*}\sHom_A(U,\Omega\nu S)
            \longrightarrow\sHom_A(U,X)\\
            &\longrightarrow\sHom_A(U,T)\xrightarrow{f_*}\sHom_A(U,\nu S).
        \end{aligned}
    \]
    By orthogonality, any nonzero map \(U\to T\) is invertible, and hence \(f_*\) is injective.
    Under Serre duality \eqref{eq:serre}, the dual of \((\Omega f)_*\) corresponds, up to sign, to the map
    \[
        \sHom_A(\nu S,\nu U)\longrightarrow\sHom_A(T,\nu U),
        \qquad g\longmapsto gf,
    \]
    which is injective by the same argument applied to the orthogonal system \(\nu\cS\).
    Thus \((\Omega f)_*\) is surjective, and exactness gives \(\sHom_A(U,X)=0\), as required.
\end{proof}

\section{Criteria for simple-minded systems}\label{sec:criterion}

Throughout this section \(A\) is self-injective and \(\cS\) is an orthogonal system in \(\stmod A\).
We write \(\cF_n=\cF_n(\cS)\) and \(\cF=\cF(\cS)\).

We first use successive left approximations to prove Theorem~\ref{thm:intro-shift}.
If \(\cS\) is finite and weakly simple-minded but not simple-minded, we apply the same construction to a syzygy \(\Omega S\notin\cF\) with \(S\in\cS\).
In this way we obtain a family of indecomposable modules of unbounded dimension (Proposition~\ref{prop:obstruction}).
This family shows that condition~(3) of Theorem~\ref{thm:intro-quantitative} fails.

\subsection{Successive left approximations}\label{subsec:approximations}

Throughout this subsection, we assume that \(\cS\) is finite.
We follow the construction in the proof of \cite[Theorem~5.6]{KL}.
For \(X\in\stmod A\) and \(S\in\cS\), put \(r_S=\dim_{D_S}\sHom_A(X,S)\) and fix a \(D_S\)-basis \(f_{S,1},\ldots,f_{S,r_S}\) of \(\sHom_A(X,S)\).
Consider the map
\[
    a:X\longrightarrow T:=\bigoplus_{S\in\cS}S^{r_S}
\]
whose components are the maps \(f_{S,i}\).
By the orthogonality of \(\cS\) and the choice of the maps \(f_{S,i}\), we have an isomorphism
\begin{equation}\label{eq:top-iso}
    \sHom_A(T,S)\xrightarrow{\ \sim\ }\sHom_A(X,S),\qquad g\longmapsto ga
\end{equation}
for each \(S\in\cS\).
In particular, \(a\) is a left approximation of \(X\) by finite direct sums of members of \(\cS\).
This means that every map in \(\stmod A\) from \(X\) to such a direct sum factors through \(a\).

Set \(X_0:=X\).
For each \(j\geq0\), take a map \(a_j:X_j\to T_j\) as above and define \(X_{j+1}\) by completing \(a_j\) to a triangle
\begin{equation}\label{eq:tower}
    X_{j+1}\xrightarrow{u_j}X_j\xrightarrow{a_j}T_j\longrightarrow\Omega^{-1}X_{j+1}.
\end{equation}
For \(S\in\cS\), we apply \(\sHom_A(-,S)\) to this triangle.
We use the following part of the resulting long exact sequence
\[
    \begin{aligned}
        \sHom_A(X_j,\Omega S)&\xrightarrow{u_j^*}\sHom_A(X_{j+1},\Omega S)\\
        &\longrightarrow\sHom_A(T_j,S)\xrightarrow{a_j^*}\sHom_A(X_j,S).
    \end{aligned}
\]
Since \(a_j^*\) is an isomorphism by \eqref{eq:top-iso}, we obtain a surjection
\begin{equation}\label{eq:onto}
    u_j^*:\sHom_A(X_j,\Omega S)\twoheadrightarrow\sHom_A(X_{j+1},\Omega S).
\end{equation}

We shall use the following lemma in the proofs of Theorem~\ref{thm:shift} and Proposition~\ref{prop:obstruction}.

\begin{lemma}\label{lem:tower}
    Let \(A\) be a self-injective algebra and \(\cS\) a finite orthogonal system in \(\stmod A\).
    For \(X\in\stmod A\), let \(X_j\) and \(u_j\) be as in \eqref{eq:tower}, with \(X_0=X\).
    For each \(m\geq 1\) there is a triangle
    \begin{equation}\label{eq:composite}
        X_m\xrightarrow{u_0\cdots u_{m-1}}X\longrightarrow U_m
        \longrightarrow\Omega^{-1}X_m,\qquad U_m\in\cF .
    \end{equation}
    If \(S\in\cS\) and \(\Omega S\in\cF_m\), then \(\sHom_A(X_m,\Omega S)=0\).
\end{lemma}

\begin{proof}
    By successive applications of the octahedral axiom, the cone \(U_m\) of \(u_0\cdots u_{m-1}\) is an iterated extension of \(T_0,\ldots,T_{m-1}\).
    This gives \eqref{eq:composite}.

    Suppose that \(S\in\cS\) and \(\Omega S\in\cF_m\).
    By \eqref{eq:onto}, the composite \(u_0\cdots u_{m-1}\) induces a surjection \(\sHom_A(X,\Omega S)\twoheadrightarrow\sHom_A(X_m,\Omega S)\).
    It therefore suffices to show that this induced map is zero.
    More generally, we show by induction on \(m\) that \(fu_0\cdots u_{m-1}=0\) for every \(f:X\to V\) with \(V\in\cF_m\).
    The case \(m=1\) follows from the approximation property of \(a_0\) and \(a_0u_0=0\).

    Let \(m>1\).
    By the definition of \(\cF_m\), there is a triangle
    \[
        U\xrightarrow{h}V\xrightarrow{g}S'\longrightarrow\Omega^{-1}U,
        \qquad U\in\cF_{m-1},\quad S'\in\cS\cup\{0\}.
    \]
    For any \(f:X\to V\), we have \(gfu_0=0\) by the case \(m=1\).
    Thus \(fu_0=h f'\) for some \(f':X_1\to U\).
    Applying the induction hypothesis to \(f'\) and the sequence of triangles starting at \(X_1\) gives \(f'u_1\cdots u_{m-1}=0\), and hence \(fu_0\cdots u_{m-1}=0\).
    Taking \(V=\Omega S\) gives the second assertion.
\end{proof}

\subsection{A criterion in terms of syzygies}

\begin{theorem}\label{thm:shift}
Let $\cS$ be a nonempty orthogonal system in $\stmod A$.
The following conditions are equivalent.
\begin{enumerate}
    \item $\cS$ is simple-minded.
    \item $\cS$ is finite and Nakayama-stable, and $\Omega\cS\subseteq\cF$.
    \item $\cS$ is finite and Nakayama-stable, and $\Omega^{-1}\cS\subseteq\cF$.
\end{enumerate}
\end{theorem}

\begin{proof}
\setlength{\emergencystretch}{1em}
\((1)\Rightarrow(2)\) and \((1)\Rightarrow(3)\): By \cite[Proposition~2.7(4)]{KL}, every simple-minded system is finite.
Together with Lemma~\ref{lem:jin} and the definition of a simple-minded system, this gives both implications.

    \((2)\Leftrightarrow(3)\): We use the argument in \cite[Lemma~3.3]{Znote}.
    Suppose that $\cS$ is finite and $\nu\cS=\cS$, and let \(S\in\cS\).
    By \eqref{eq:serre}, we can take a nonzero map \(f:S\to\Omega\nu S\).
    Completing \(f\) to a triangle gives the triangles
    \[
        \begin{aligned}
            S&\xrightarrow{f}\Omega\nu S\longrightarrow V\longrightarrow\Omega^{-1}S,\\
            V&\longrightarrow\Omega^{-1}S\xrightarrow{-\Omega^{-1}f}\nu S
            \longrightarrow\Omega^{-1}V.
        \end{aligned}
    \]
    Since \(S,\nu S\in\cS\) and \(\cF\) is extension-closed, it follows from Lemma~\ref{lem:dugas}(1) that
    \[
        \Omega\nu S\in\cF\ \Longleftrightarrow\ V\in\cF\ \Longleftrightarrow\ \Omega^{-1}S\in\cF.
    \]
    The equivalence between (2) and (3) now follows from \(\nu\cS=\cS\).

    \((2)\Rightarrow(1)\): Suppose that (2) holds, and hence so does (3).
    To prove \(\cF=\stmod A\), it suffices to obtain a decomposition into mutually orthogonal triangulated subcategories
    \[
        \stmod A=\cF\oplus\cF^\perp.
    \]
    Indeed, since \(A\) is indecomposable and non-semisimple, all its simple modules are nonprojective and the Gabriel quiver of $A$ is connected.
    In such a decomposition, there are no nonsplit extensions between simple modules in different summands.
    Hence all simple modules belong to the same summand.
    Since they generate \(\stmod A\) by extensions, the other summand must be zero.
    As \(\cS\) is nonempty, we have \(\cF\ne0\).
    Thus \(\cF^\perp=0\) and \(\cF=\stmod A\).

    We now prove the required decomposition.
    As \(\Omega\cS\subseteq\cF\) and \(\Omega^{-1}\cS\subseteq\cF\), the extension closure \(\cF\) is closed under both shifts.
    Hence \(\cF\) is thick by Lemma~\ref{lem:dugas}(2).
    Also, \(\nu\cS=\cS\) gives \(\nu\cF=\cF\).
    Therefore \(\Omega\nu\cF=\cF\) and, by Serre duality, \({}^\perp\cF=\cF^\perp\).

    Since \(\cS\) is finite, there is an \(m\geq1\) such that \(\Omega\cS\subseteq\cF_m\).
    For \(X\in\stmod A\), consider the triangle \eqref{eq:composite} of Lemma~\ref{lem:tower}, which has the form
    \[
        X_m\longrightarrow X\longrightarrow U_m\longrightarrow\Omega^{-1}X_m,
        \qquad U_m\in\cF.
    \]
    The second assertion of Lemma~\ref{lem:tower} gives \(\Omega^{-1}X_m\in{}^\perp\cS={}^\perp\cF=\cF^\perp\).
    In particular, the map \(U_m\to\Omega^{-1}X_m\) is zero.
    Thus \(X\cong U_m\oplus X_m\), with \(X_m\in\cF^\perp\) as the latter is closed under shifts.
    This gives the required decomposition.
\end{proof}

For symmetric algebras, the Nakayama-stability condition in Theorem~\ref{thm:shift} is automatic.
Thus a nonempty orthogonal system $\cS$ is simple-minded if and only if it is finite and $\Omega\cS\subseteq\cF$.

\subsection{Dimensions of stable morphism spaces}\label{subsec:dimensions}

For a projective-free \(A\)-module \(X\), the multiplicity of a simple module \(L\) in the top of \(X\) is given by \(\dim_{D_L}\sHom_A(X,L)\), where \(D_L=\sEnd_A(L)\) (see Lemma~\ref{lem:epi}).
Thus \(X\) has multiplicity-free top if and only if \(\dim_{D_L}\sHom_A(X,L)\leq1\) for every simple module \(L\).
In this case each indecomposable projective occurs at most once in the projective cover of \(X\), so the dimensions of all such \(X\) are bounded.

We now consider projective-free modules \(X\) satisfying \(\dim_{D_S}\sHom_A(X,S)\leq1\) for all \(S\in\cS\).
We ask for which orthogonal systems \(\cS\) the dimensions of these modules are bounded.

By Lemma~\ref{lem:jin} and Theorem~\ref{thm:shift}, a finite weakly simple-minded system $\cS$ fails to be simple-minded precisely when $\Omega\cS\nsubseteq\cF$.

\begin{proposition}\label{prop:obstruction}
    Suppose that \(\cS\) is finite and weakly simple-minded, but not simple-minded.
    Then there exist an \(S\in\cS\), a sequence of indecomposable modules \(Y_j\in\cF\) with unbounded dimensions, and maps \(f_j:Y_j\to S\) such that each \(f_j\) induces an isomorphism
    \[
        \sHom_A(S,S')\xrightarrow{\ \sim\ }\sHom_A(Y_j,S'),
        \qquad g\longmapsto gf_j,
    \]
    for every \(S'\in\cS\).
\end{proposition}

\begin{proof}
    Take \(S\in\cS\) with \(\Omega S\notin\cF\) and apply the construction in Subsection~\ref{subsec:approximations} to \(X_0:=\Omega S\).
    Recall that \(a_j:X_j\to T_j\) in \eqref{eq:tower} is a left approximation by finite direct sums of members of \(\cS\).
    By Lemma~\ref{lem:tower}, none of the \(X_j\) can be zero (otherwise \(X_0\cong U_j\in\cF\)).
    Put \(Y_j:=\Omega^{-1}X_j\) for \(j\geq0\).
    Since \(X_0=\Omega S\), we may take \(Y_0=S\).
    Rotating the triangles in \eqref{eq:tower}, we get
    \[
        T_j\longrightarrow Y_{j+1}\xrightarrow{v_j}Y_j
        \longrightarrow\Omega^{-1}T_j,
    \]
    where the signs are chosen so that \(v_j=\Omega^{-1}u_j\).
    In particular, by induction on \(j\) we have \(Y_j\in\cF\).

    For each \(S'\in\cS\), the functor \(\Omega^{-1}\) induces natural isomorphisms \(\sHom_A(X_j,\Omega S')\cong\sHom_A(Y_j,S')\).
    Under these isomorphisms, the map \(u_j^*\) in \eqref{eq:onto} corresponds to composition with \(v_j\).
    Thus we obtain a sequence of surjections
    \[
        \sHom_A(S,S')\twoheadrightarrow\sHom_A(Y_1,S')
        \twoheadrightarrow\sHom_A(Y_2,S')\twoheadrightarrow\cdots .
    \]
    In particular, \(\sHom_A(Y_j,S')=0\) for \(S'\ne S\), and \(\dim_{D_S}\sHom_A(Y_j,S)\leq1\) for all \(j\).
    On the other hand, the latter spaces cannot be zero, since \(Y_j\ne0\) and \({}^\perp\cS=0\).
    Therefore, the composites \(f_j:=v_0\cdots v_{j-1}:Y_j\to S\) induce the asserted isomorphisms
    \[
        f_j^*\colon\sHom_A(S,S')\xrightarrow{\ \sim\ }\sHom_A(Y_j,S'),
        \qquad g\longmapsto gf_j.
    \]
    Note also that \(Y_j\) must be indecomposable, as each of its nonzero summands contributes to the one-dimensional \(D_S\)-space \(\sHom_A(Y_j,S)\).

    Finally, suppose that the dimensions of the \(Y_j\) are bounded.
    Since \(a_j\ne0\) by weak generation, the maps \(v_j\) are non-isomorphisms.
    Choose projective-free representatives for the \(Y_j\) and representatives of the maps \(v_j\) in \(\modA\).
    The Harada--Sai lemma \cite{HS} (cf. \cite[Chapter~VI, Corollary~1.3]{ARS}) says that the composition of sufficiently many of these maps must be zero, contradicting \(v_0\cdots v_{j-1}\ne0\) in \(\stmod A\) for every \(j\geq1\).
\end{proof}

The following theorem shows that this boundedness condition characterizes simple-minded systems among nonempty orthogonal systems.

\begin{theorem}\label{thm:quantitative}
    Let \(\cS\) be a nonempty orthogonal system in \(\stmod A\).
    The following conditions are equivalent.
    \begin{enumerate}
        \item \(\cS\) is simple-minded.
        \item There exists \(c>0\) such that, for every nonzero projective-free \(A\)-module \(X\), there is some \(S\in\cS\) with
        \[
            \dim_{D_S}\sHom_A(X,S)\geq c\dim_k X.
        \]
        \item For projective-free \(A\)-modules \(X\) satisfying
        \[
            \dim_{D_S}\sHom_A(X,S)\leq 1\qquad(S\in\cS),
        \]
        there is a uniform bound on \(\dim_k X\).
    \end{enumerate}
\end{theorem}

\begin{proof}
    \((1)\Rightarrow(2)\): Let \(X\) be a nonzero projective-free \(A\)-module.
    To bound \(\dim_k X\) using its projective cover, we first estimate \(\dim_k\sHom_A(X,L)\) for each simple \(A\)-module \(L\).
    Since \(\cS\) is simple-minded, it is finite and for each \(L\) there exists \(m_L\) with \(L\in\cF_{m_L}\).
    Choose \(S\in\cS\) such that \(\dim_k\sHom_A(X,S)\) is maximal.
    Let \(S_1,\ldots,S_{m_L}\in\cS\cup\{0\}\) be the factors of a filtration of \(L\).
    Applying \(\sHom_A(X,-)\) to the corresponding triangles, we obtain
    \[
        \dim_k\sHom_A(X,L)\leq\sum_{i=1}^{m_L}\dim_k\sHom_A(X,S_i)\leq m_L\dim_k\sHom_A(X,S).
    \]
    Recall that the projective cover of \(X\) is given by
    \[
        P(X)\cong\bigoplus_L P(L)^{r_L},\qquad
        r_L=\dim_{\End_A(L)}\Hom_A(X,L),
    \]
    where the sum is taken over all isomorphism classes of simple \(A\)-modules.
    By Lemma~\ref{lem:epi}, it follows that
    \[
        \begin{aligned}
            \dim_k X\leq\dim_k P(X)
            &\leq\sum_L \dim_k P(L)\,\dim_k\sHom_A(X,L)\\
            &\leq\Bigl(\sum_L m_L\dim_k P(L)\Bigr)\dim_k\sHom_A(X,S).
        \end{aligned}
    \]
    Thus we can take \(c=1/C\) in (2), where
    \[
        C=\Bigl(\sum_L m_L\dim_k P(L)\Bigr)\max_{S'\in\cS}\dim_k D_{S'}.
    \]

    \((2)\Rightarrow(3)\): Clear, since \(\dim_k X\leq1/c\) for all the modules in (3).

    \((3)\Rightarrow(1)\): First note that \(\cS\) must be finite, since any finite direct sum of distinct members of \(\cS\) satisfies the condition on stable Hom-spaces in (3).
    Similarly, \(\cS\) must be weakly simple-minded, since otherwise there is a nonzero \(Y\in{}^\perp\cS\) and the dimensions of the modules \(Y^{\oplus n}\) are unbounded, contradicting (3).
    The claim now follows from Proposition~\ref{prop:obstruction}.
\end{proof}

\section{Reduction to string algebras}\label{sec:biserial}

Let \(A\) be a split self-injective biserial algebra, and fix a projective-free \(A\)-module \(T\) such that \(\sHom_A(X,T)\ne0\) for every nonzero projective-free \(A\)-module \(X\).
For a projective-free \(A\)-module \(X\), put
\[
    d_T(X):=\dim_k\sHom_A(X,T).
\]
We shall show that there exists a constant \(C>0\), independent of \(X\), such that
\begin{equation}\label{eq:bound}
    \dim_k X\leq C d_T(X)
\end{equation}
for every projective-free \(A\)-module \(X\).

\subsection{Reduction to an algebraically closed field}\label{subsec:base}

\begin{definition}[{\cite{VCB}}]
An \(A\)-module is called \emph{uniserial} if its submodules are totally ordered by inclusion.
An algebra \(A\) is called \emph{biserial} if, for every indecomposable projective left or right \(A\)-module \(P\), there exist uniserial submodules \(U,V\) of \(\rad P\) such that
\[
    \rad P=U+V,\qquad U\cap V\text{ is either zero or simple}.
\]
Here we allow \(U\) or \(V\) to be zero.
\end{definition}

Let $A'$ be a basic algebra Morita equivalent to $A$, and let $G:\operatorname{mod}A\to\operatorname{mod} A'$ be a $k$-linear Morita equivalence.
Note that $A'$ is again split, self-injective and biserial.
Moreover, $G$ preserves projective-free modules and induces an equivalence between the stable module categories.
In particular, we have $d_T(X)=d_{G(T)}(G(X))$.

Since $A'$ is split basic, each simple $A'$-module is one-dimensional over $k$.
Thus $\dim_k G(X)$ is the composition length of $X$.
Let $b$ be the maximal dimension of a simple $A$-module.
Comparing the dimensions of the composition factors of $X$ and $G(X)$, we obtain
\[
    \dim_k G(X)\leq\dim_k X\leq b\dim_k G(X).
\]
Hence, if \eqref{eq:bound} holds for $A'$ and $G(T)$ with constant $C$, then it holds for $A$ and $T$ with constant $bC$.
We may therefore assume that $A$ is basic.

For a field extension \(F/k\), we use the notation \(A_F=A\otimes_k F\) and \(X_F=X\otimes_k F\) for an algebra \(A\) and an \(A\)-module \(X\), respectively.

\begin{lemma}\label{lem:closure}
Let $A$ be a split basic self-injective biserial algebra and $K$ an algebraic closure of $k$.
Then $A_K$ is again a basic self-injective biserial algebra.
For any projective-free $A$-module $T$, the module $T_K$ is projective-free, and we have
\[
    \left\{\frac{d_T(X)}{\dim_k X}\ \middle|\ 0\ne X\in\stmod A\right\}
    =
    \left\{\frac{d_{T_K}(Z)}{\dim_K Z}\ \middle|\ 0\ne Z\in\stmod A_K\right\}.
\]
\end{lemma}

\begin{proof}
Since $A$ is split basic, we have $\rad A_K=(\rad A)_K$ and $\soc A_K=(\soc A)_K$.
In particular, $A_K$ is basic and has the same ordinary quiver as $A$.
By \cite[Corollary~5.2]{XZ}, the algebra $A_K$ is self-injective.
Since $T$ is projective-free, we have $T_K\soc A_K=0$, so $T_K$ is projective-free by Lemma~\ref{lem:socle}.
Let $P$ be an indecomposable projective left or right $A$-module, and write $\rad P=U+V$ as in the definition of biseriality.
Since $A$ is split basic, the nonzero radical layers of $U$ and $V$ are one-dimensional over $k$.
Hence $U_K$ and $V_K$ are again uniserial, and we have
\[
    \rad(P_K)=U_K+V_K,\qquad U_K\cap V_K=(U\cap V)_K.
\]
Thus $A_K$ is biserial.

For any field extension $F/k$, the base change formula for Hom-spaces and the exactness of $-\otimes_k F$ give
\begin{equation}\label{eq:base-change}
    \sHom_A(X,T)\otimes_k F\cong\sHom_{A_F}(X_F,T_F).
\end{equation}
Taking $F=K$, we have $d_T(X)=d_{T_K}(X_K)$ and $\dim_k X=\dim_K X_K$.
Since $X_K$ is projective-free whenever $X$ is, this gives the inclusion from left to right.

Conversely, let $Z$ be a nonzero projective-free $A_K$-module.
Since $K/k$ is algebraic, we can take a finite extension $F/k$ contained in $K$ and an $(A/\soc A)_F$-module $Y$ such that $Z\cong Y\otimes_F K$.
Let $X$ be the restriction of $Y$ to $A$, which is projective-free by Lemma~\ref{lem:socle}.
Since $A\subseteq A_F$ is a Frobenius extension (see the proof of \cite[Corollary~2.4]{Xi}), extension of scalars is both left and right adjoint to restriction.
As both functors preserve projectives, we have an isomorphism $ \sHom_A(X,T)\cong\sHom_{A_F}(Y,T_F)$ of $k$-vector spaces.
Applying \eqref{eq:base-change} to the extension $K/F$, we obtain
\[
    d_T(X)=[F:k]d_{T_K}(Z),\qquad
    \dim_k X=[F:k]\dim_K Z.
\]
This gives the reverse inclusion.
\end{proof}

\subsection{The socle quotient}

By the preceding reduction, we may assume that $A$ is basic and $k$ is algebraically closed.
Put $B:=A/\soc A$.
By Lemma~\ref{lem:socle}, the projective-free $A$-modules are precisely the $B$-modules.
We shall show that $B$ is a string algebra.
Note that $B$ need not be indecomposable or non-semisimple.

\begin{definition}\label{def:biserial}
Let $A$ be an algebra.
We consider bound quiver presentations $A=kQ/I$ in which at most two arrows start and at most two arrows end at each vertex of $Q$.
\begin{enumerate}
    \item The algebra $A$ is called \emph{special biserial} if it admits such a presentation in which, for each arrow $a\in Q_1$, there is at most one arrow $b$ with $ab\ne0$ and at most one arrow $c$ with $ca\ne0$.
    If, in addition, $I$ is generated by paths, then $A$ is called a \emph{string algebra}.

    \item (cf.~\cite[Definition~1]{AZ}) The algebra $A$ is called \emph{stably biserial} if it is self-injective and admits such a presentation in which, for each arrow $a\in Q_1$, there is at most one arrow $b$ and at most one arrow $c$ such that
    \[  ab\notin a(\rad A)b+\soc A,\qquad
        ca\notin c(\rad A)a+\soc A,   \]
    respectively.
\end{enumerate}
\end{definition}

For the role of stably biserial algebras in the study of stable equivalences, we refer to \cite[Theorem~0.1]{Po} and \cite[Theorem~2]{AZ}.
The following proposition relates the notions introduced above.

\begin{proposition}\label{prop:biserial}
Let $A$ be a basic self-injective algebra over an algebraically closed field $k$.
The following conditions are equivalent.
\begin{enumerate}
    \item $A$ is biserial.
    \item $A$ is stably biserial.
    \item $A/\soc A$ is a string algebra.
\end{enumerate}
\end{proposition}

\begin{proof}
$(1)\Rightarrow(2)$: By the description of biserial algebras in \cite{VCB} (see also \cite[Corollary~2.4 and Lemma~2.5]{Ku}), we can choose a presentation of $A$ as in Definition~\ref{def:biserial} such that, for each arrow $a$, there is at most one arrow $b$ with $ab\notin\soc A$ and at most one arrow $c$ with $ca\notin\soc A$.
In particular, $A$ is stably biserial.

$(2)\Rightarrow(3)$: This follows from \cite[Section~4]{AZ}.

$(3)\Rightarrow(1)$: Put $B=A/\soc A$ and let $P=eA$ be an indecomposable projective right $A$-module.
Since $B$ is a string algebra, we can write $\rad(eB)=\overline U\oplus\overline V$, where $\overline U$ and $\overline V$ are uniserial (possibly zero).
Let $U$ and $V$ be their inverse images under the canonical epimorphism $\rad P\to\rad(eB)$.
Since $\soc P$ is simple and essential in $P$, both $U$ and $V$ are uniserial.
Moreover,
\[
    \rad P=U+V,\qquad U\cap V=\soc P.
\]
The argument for indecomposable projective left modules is analogous.
\end{proof}

\subsection{String and band modules}

Let $B=kQ/I$ be a string algebra.
We recall the construction of its indecomposable modules following \cite{BR,CB}.
For each arrow $a:v\to v'$, we denote its formal inverse by $a^{-1}:v'\to v$.
We refer to arrows and their formal inverses as direct and inverse letters, respectively.

A \emph{string} is a walk $w=c_1\cdots c_\ell$ in direct and inverse letters such that $c_{i+1}\ne c_i^{-1}$ for $1\leq i<\ell$, and neither $w$ nor its inverse contains a path in $I$ as a subword.
We write $\ell(w)=\ell$ and denote by $v_0,\ldots,v_\ell$ the successive vertices of $w$.
The corresponding \emph{string module} $M(w)$ has a basis $z_0,\ldots,z_\ell$ over $k$, with $z_i\in M(w)e_{v_i}$.
The nonzero actions of arrows on the basis elements are given by
\[
    z_{i-1}a=z_i\quad\text{if }c_i=a,\qquad
    z_i a=z_{i-1}\quad\text{if }c_i=a^{-1}.
\]
In particular, the trivial string at $v$ gives the simple module $S_v$.

A nonempty closed walk $u$ is called a \emph{cyclic word} if $u^n$ is a string for every $n\geq1$.
A \emph{band} is a cyclic word which is not a proper power.

Let $u=c_1\cdots c_\ell$ be a cyclic word with successive vertices $v_0,\ldots,v_\ell=v_0$, and let $H\in\GL_m(k)$.
We define a module $M(u,H)$ by taking a copy $V_i$ of $k^m$ at each position $i$ of $u$, for $0\leq i<\ell$.
Thus
\[
    M(u,H)e_v=\bigoplus_{\substack{0\leq i<\ell\\v_i=v}}V_i
    \qquad(v\in Q_0).
\]
Put $V_\ell=V_0$, and let $h_i:V_{i-1}\to V_i$ be the identity for $1\leq i<\ell$ and $h_\ell=H$.
If $c_i=a$ (resp.~$c_i=a^{-1}$), the arrow $a$ acts from $V_{i-1}$ to $V_i$ by $h_i$ (resp.~from $V_i$ to $V_{i-1}$ by $h_i^{-1}$).
All other components of the arrow maps are zero.
By a change of basis, we may place $H$ at any letter of $u$.
In particular, if $u'$ is a cyclic permutation of $u$, then $M(u,H)\cong M(u',H)$.

By \cite{BR} (see also \cite[Theorems~1.1 and~1.2]{CB}), every indecomposable $B$-module is isomorphic to a string module $M(w)$ or a \emph{band module} $M(u,H)$, where $u$ is a band and $H$ is an invertible Jordan block.
Note that
\[
    \dim_k M(w)=\ell(w)+1,\qquad
    \dim_k M(u,H)=m\ell(u).
\]

\section{The case of biserial algebras}\label{sec:words}

Throughout Subsections~\ref{subsec:graph} and~\ref{subsec:cycles}, we assume that $A$ is basic, self-injective and biserial, and that $k$ is algebraically closed.
Put $B=A/\soc A$ and fix a string presentation $B=kQ/I$ as in Proposition~\ref{prop:biserial}.
By Lemma~\ref{lem:socle}, we identify the projective-free $A$-modules with the $B$-modules.
For $B$-modules $X$ and $T$, we put $d_T(X)=\dim_k\sHom_A(X,T)$.

\subsection{Stable maps from string modules}\label{subsec:graph}

Fix a $B$-module $T$. We will construct a finite weighted quiver to compute $d_T(M(w))$ for each string $w$.
To do this, we first determine how $d_T(M(w))$ changes when we add a letter to $w$.

Let $0\to\Omega T\to P\to T\to0$ be the short exact sequence given by a projective cover of $T$ in $\modA$. Since $A$ is self-injective, $\Omega T$ is projective-free and hence is a $B$-module.
For any $B$-module $X$, applying $\Hom_A(X,-)$ gives an exact sequence
\[
    0\longrightarrow\Hom_B(X,\Omega T)\longrightarrow\Hom_A(X,P)
    \longrightarrow\Hom_B(X,T)\longrightarrow\sHom_A(X,T)\longrightarrow0.
\]
Putting $Y:=T\oplus\Omega T$, we obtain
\begin{equation}\label{eq:stable}
    d_T(X)=\dim_k\Hom_B(X,Y)-\dim_k\Hom_A(X,P).
\end{equation}

Let $w$ be a string and $c$ a letter ending at $v'$ such that $wc$ is again a string.
By the construction of string modules, we have the following short exact sequences:
\[
    \begin{cases}
        0\to S_{v'}\to M(wc)\to M(w)\to0 & \text{if }c\text{ is direct},\\
        0\to M(w)\to M(wc)\to S_{v'}\to0 & \text{if }c\text{ is inverse}.
    \end{cases}
\]
Since $P$ is injective, in both cases we have
\[
    \dim_k\Hom_A(M(wc),P)-\dim_k\Hom_A(M(w),P)=\dim_k\Hom_A(S_{v'},P).
\]
By \eqref{eq:stable}, it remains to determine how $\dim_k\Hom_B(M(w),Y)$ changes when we append $c$ to $w$.

\begin{lemma}\label{lem:graph}
There exists a finite quiver $\Gamma$ with a vertex $s_v$ for each $v\in Q_0$, and with a letter and an integer weight assigned to each arrow, satisfying the following properties.
\begin{enumerate}
    \item Reading the labels gives a bijection between paths in $\Gamma$ starting at $s_v$ and strings starting at $v$, as illustrated below:
    \[
    \begin{tikzcd}[column sep=large]
        p:\quad s_v=x_0 \arrow[r,"{(c_1,m_1)}"] &
        x_1 \arrow[r,"{(c_2,m_2)}"] &
        \cdots \arrow[r,"{(c_\ell,m_\ell)}"] &
        x_\ell \\
        w:\quad v=v_0 \arrow[r,"c_1"'] &
        v_1 \arrow[r,"c_2"'] &
        \cdots \arrow[r,"c_\ell"'] &
        v_\ell
    \end{tikzcd}
    \]
    where $c_i$ and $m_i$ are the label and weight of the $i$-th arrow of $p$, respectively.
    Every vertex of $\Gamma$ is reachable from some $s_v$, and each $s_v$ is a source of $\Gamma$.
    Two nontrivial strings corresponding to paths with the same endpoint in $\Gamma$ have the same last letter.

    \item For a path $p$ and the corresponding string $w$ as in (1), we have
    \[
        d_T(M(w))=d_T(S_v)+\operatorname{wt}(p),
        \qquad \operatorname{wt}(p):=\sum_{i=1}^{\ell}m_i.
    \]
\end{enumerate}
\end{lemma}

\begin{proof}
    Recall that $Y=T\oplus\Omega T$.
    Let $w=c_1\cdots c_j$ be a string with successive vertices $v_0,\ldots,v_j$, and let $z_0,\ldots,z_j$ be the basis of $M(w)$ as above.
 A homomorphism $f:M(w)\to Y$ is determined by the tuple $(y_0,\ldots,y_j)$ with $y_i=f(z_i)\in Ye_{v_i}$, subject to the following conditions:
\begin{enumerate}[label=\textup{(\roman*)}]
    \item $y_{i-1}a=y_i$ if $c_i=a$, and $y_i a=y_{i-1}$ if $c_i=a^{-1}$;
    \item $y_i a=0$ for each arrow $a$ starting at $v_i$ with $z_i a=0$.
\end{enumerate}
Let $W(w)\subseteq Ye_{v_j}$ be the space of all possible last entries $y_j$ of tuples satisfying these conditions except for (ii) at $i=j$.
In particular, if $w$ is the trivial string at $v$, then $W(w)=Ye_v$.

Let $c$ be a letter ending at $v'$ such that $wc$ is a string.
Denote by $W'$ the subspace of $W(w)$ obtained by imposing condition (ii) at position $j$ of $wc$.
Then
\[
    W(wc)=
    \begin{cases}
        W'a & \text{if }c=a,\\
        \{y\in Ye_{v'}\mid ya\in W'\} & \text{if }c=a^{-1}.
    \end{cases}
\]
Note that the equations defining $W'$ in $W(w)$ depend only on $c$ and the last letter of $w$ (or on $c$ alone when $w$ is trivial).

We first show that there are only finitely many possible subspaces $W(w)$.
Fix a decomposition of $Y$ into string and band modules, and write each $Ye_v$ as the direct sum of the spaces corresponding to the occurrences of $v$ in these strings and bands.
Under the action of an arrow, each such summand is either mapped to zero or mapped isomorphically onto another summand, and distinct summands with nonzero images have distinct images.
Hence taking images, inverse images and intersections with kernels of arrow maps preserves sums of these summands.
By the above description of $W(wc)$ and induction on the length of $w$, each $W(w)$ is a sum of some of the fixed summands of $Ye_{v_j}$.
In particular, there are only finitely many possibilities for $W(w)$.

Now consider the evaluation maps
\[
    \begin{aligned}
        E_w:\Hom_B(M(w),Y)&\longrightarrow Ye_{v_j},
        & f&\longmapsto f(z_j),\\
        E_{wc}:\Hom_B(M(wc),Y)&\longrightarrow Ye_{v_j}\oplus Ye_{v'},
        & g&\longmapsto(g(z_j),g(z_{j+1})).
    \end{aligned}
\]
By identifying $(y_0,\ldots,y_{j-1},0)$ with $(y_0,\ldots,y_{j-1},0,0)$, we have $\ker E_w\cong\ker E_{wc}$.
Moreover, $\operatorname{Im}E_w$ is obtained from $W(w)$ by imposing condition (ii) at the last position of $w$, whereas $\operatorname{Im}E_{wc}$ consists of the pairs $(y,y')\in W'\oplus Ye_{v'}$ satisfying
\[
    \begin{cases}
        ya=y' & \text{if }c=a,\\
        y'a=y & \text{if }c=a^{-1},
    \end{cases}
\]
together with condition (ii) at the last position of $wc$.
By \eqref{eq:stable} and the computation preceding the lemma, we obtain
\[
    d_T(M(wc))-d_T(M(w))
    =\dim_k\operatorname{Im}E_{wc}
    -\dim_k\operatorname{Im}E_w
    -\dim_k\Hom_A(S_{v'},P).
\]
Thus both $W(wc)$ and the above difference are determined by $W(w)$, the terminal vertex of $w$, its last letter (when $w$ is nontrivial), and $c$.

Choose $q\geq2$ such that $I$ is generated by paths of length at most $q$.
We associate to each string $w=c_1\cdots c_j$ the triple
\[
    \bigl(v_j,c_{j-r+1}\cdots c_j,W(w)\bigr),
    \qquad r=\min\{j,q-1\},
\]
where the second entry is empty when $j=0$.
The vertices of $\Gamma$ are the triples obtained in this way, with $s_v$ corresponding to the trivial string at $v$.
By the choice of $q$, whether $wc$ is a string depends only on the first two entries of the triple and the letter $c$.
For each triple, choose a string $w$ representing it.
For each letter $c$ such that $wc$ is a string, we draw a single arrow from this triple to the one associated to $wc$, with label $c$ and weight $d_T(M(wc))-d_T(M(w))$.
By the preceding computations, the target and weight of this arrow are independent of the choice of $w$.

By construction, $\Gamma$ is finite, and every vertex is reachable from some $s_v$.
Each $s_v$ is a source, and the second entry of every other vertex determines the last letter of the corresponding strings.
Reading the labels of the arrows gives the bijection in (1), and summing their weights gives the formula in (2).
\end{proof}

We illustrate the construction of $\Gamma$ in the following example.

\begin{example}
Let $A=k[a,b]/(a^2,b^2)$, a symmetric biserial algebra, and let $S$ be its unique simple module.
The socle quotient $B=A/\soc A$ is the string algebra given by the quiver
\[
    Q=\begin{tikzcd}
        v \arrow[loop left,"a"] \arrow[loop right,"b"]
    \end{tikzcd}
\]
with relations $a^2=ab=ba=b^2=0$.
Every nontrivial string consists of alternating direct and inverse letters and is uniquely determined by its first letter and its length.

We take $T=S$ and associate to $(A,S)$ the following weighted quiver $\Gamma$, where $s_v$ corresponds to the trivial string and $x_c$ to the strings ending with the letter $c$.
Each arrow is labelled by a pair consisting of a letter and an integer weight.
\[
\begin{tikzcd}[row sep=large,column sep=large]
    x_a \arrow[rr,bend left=18,"{(b^{-1},1)}"]
    && x_{b^{-1}} \arrow[ll,bend left=18,"{(a,0)}"]\\
    & s_v
    \arrow[ul,"{(a,0)}"]
    \arrow[ur,"{(b^{-1},0)}"']
    \arrow[dl,"{(b,0)}"']
    \arrow[dr,"{(a^{-1},0)}"] &\\
    x_b \arrow[rr,bend left=18,"{(a^{-1},1)}"]
    && x_{a^{-1}} \arrow[ll,bend left=18,"{(b,0)}"]
\end{tikzcd}
\]
The arrows starting at $x_c$ describe the possible extensions of a string ending with $c$.
Thus reading the labels gives a bijection between paths in $\Gamma$ starting at $s_v$ and strings in $Q$.
For instance, the string $w=ab^{-1}ab^{-1}$ corresponds to the path
\[
    p:\quad s_v\xrightarrow{(a,0)}x_a
    \xrightarrow{(b^{-1},1)}x_{b^{-1}}
    \xrightarrow{(a,0)}x_a
    \xrightarrow{(b^{-1},1)}x_{b^{-1}}.
\]

By Lemma~\ref{lem:epi}, $d_S(M(w))=\dim_k(M(w)/M(w)\rad B)$.
In the string basis of $M(w)$, the dimension of the top is unchanged when a direct letter is appended, and increases by one when an inverse letter is appended to a nontrivial string.
Appending a letter to the trivial string does not change the dimension of the top.
This gives the weights in $\Gamma$.
Hence, for any path $p$ starting at $s_v$ with label $w$, we have
\[
    d_S(M(w))=1+\operatorname{wt}(p).
\]
Thus $\Gamma$ satisfies the properties of Lemma~\ref{lem:graph}.

In particular, the two directed cycles in $\Gamma$ have length two and weight one, corresponding to the cyclic words $ab^{-1}$ and $ba^{-1}$.
For $w=(ab^{-1})^n$, we obtain
\[
    \dim_k M(w)=2n+1,\qquad d_S(M(w))=n+1.
\]
\end{example}

\subsection{Proof of the main theorem}\label{subsec:cycles}

Note that a position in a cyclic word $u$ is called a \emph{sink} if both adjacent arrows point towards it.
Since $B$ is finite-dimensional, every cyclic word contains both direct and inverse letters, and hence has a sink.
Up to cyclic permutation, we may therefore assume that $u$ starts with an inverse letter and ends with a direct letter.

A vector $z\in k^m$ is called a \emph{cyclic vector} for $H\in\GL_m(k)$ if $z,Hz,\ldots,H^{m-1}z$ form a basis of $k^m$.
The following lemma compares $M(u,H)$ with $M(u^m)$ (cf.~\cite[Lemma~3.3]{Bleher} and \cite[Lemma~6.4]{CD}).

\begin{lemma}\label{lem:cutband}
Let $u$ be a cyclic word starting at a sink at $v$, and let $H\in\GL_m(k)$ admit a cyclic vector.
Then there is a short exact sequence
\[
    0\longrightarrow S_v\longrightarrow M(u^m)
    \longrightarrow M(u,H)\longrightarrow0.
\]
In particular, for any $B$-module $T$ we have
\begin{equation}\label{eq:cutband}
    d_T(M(u,H))-d_T(\Omega^{-1}S_v)\leq d_T(M(u^m))\leq d_T(M(u,H))+d_T(S_v).
\end{equation}
\end{lemma}

\begin{proof}
Put $\ell=\ell(u)$ and choose a cyclic vector $z$ for $H$.
Write the basis of $M(u^m)$ as
\[
    \{z_{j,i}\mid 0\leq j<m,\ 0\leq i<\ell\}
    \cup\{z_{m,0}\},
\]
where $z_{j,i}$ corresponds to position $i$ in the $(j+1)$-st copy of $u$, and $z_{m,0}$ is the last basis vector.
Let $V_i=k^m$ be the space at position $i$ of $M(u,H)$.
Define
\[
    \pi:M(u^m)\longrightarrow M(u,H),\qquad
    z_{j,i}\longmapsto H^jz\in V_i.
\]
By construction, $\pi$ commutes with the arrow maps.
In particular, both endpoints of $u^m$ are mapped to the sink at position zero of $u$.

Since $z,Hz,\ldots,H^{m-1}z$ form a basis of $k^m$, the map $\pi$ is surjective and its kernel is one-dimensional.
Moreover, the kernel is contained in the space spanned by $z_{0,0},\ldots,z_{m,0}$.
These basis vectors are annihilated by all arrows and lie over $v$, so $\ker\pi\cong S_v$.

Applying $\sHom_A(-,T)$ to the associated triangle gives an exact sequence
\[
    \sHom_A(\Omega^{-1}S_v,T)\longrightarrow\sHom_A(M(u,H),T)\longrightarrow\sHom_A(M(u^m),T)\longrightarrow\sHom_A(S_v,T),
\]
from which \eqref{eq:cutband} follows.
\end{proof}

\begin{lemma}\label{lem:cycle}
Let $T$ be a $B$-module and let $\Gamma$ be the weighted quiver constructed for $T$ in Lemma~\ref{lem:graph}.
Suppose that $d_T(X)>0$ for every nonzero $B$-module $X$.
Then every nonempty directed cycle in $\Gamma$ has positive weight.
\end{lemma}

\begin{proof}
Let $u$ be the label of a nonempty directed cycle in $\Gamma$ of weight $a$.
By Lemma~\ref{lem:graph}(1), the cycle is reachable from some $s_v$ and can be traversed arbitrarily many times.
Hence $u$ is a cyclic word.
Up to cyclic permutation, we may assume that $u$ starts at a sink at a vertex $v$ of $Q$.

Let $w$ be the label of a path from a source $s_{v'}$ to the starting point of the cycle.
By Lemma~\ref{lem:graph}(2), we have
\[
    d_T(M(wu^m))=d_T(M(w))+ma
    \qquad(m\geq1).
\]
Since the paths labelled by $w$ and $wu$ have the same endpoint in $\Gamma$, the string $w$ is nontrivial and has the same last letter as $u$.
In particular, $w$ ends with a direct letter and $u$ starts with an inverse letter.
Identifying the last basis vector of $M(w)$ with the first basis vector of $M(u^m)$ gives a short exact sequence
\[
    0\longrightarrow S_v\longrightarrow M(w)\oplus M(u^m)
    \longrightarrow M(wu^m)\longrightarrow0.
\]
Applying $\sHom_A(-,T)$ to the associated triangle, we obtain
\[
        d_T(M(u^m))\leq d_T(M(wu^m))-d_T(M(w))+d_T(S_v)=ma+d_T(S_v).
\]

For each $m\geq1$, choose pairwise distinct nonzero scalars $\lambda_1,\ldots,\lambda_m\in k$ and put $H=\operatorname{diag}(\lambda_1,\ldots,\lambda_m)$.
By the Vandermonde determinant, $z=(1,\ldots,1)^{\mathsf T}$ is a cyclic vector for $H$.
Moreover,
\[
    M(u,H)\cong\bigoplus_{i=1}^m M(u,\lambda_i),
\]
so $d_T(M(u,H))\geq m$ by assumption.
Lemma~\ref{lem:cutband} now gives
\[
    m\leq d_T(M(u,H))
    \leq ma+d_T(S_v)+d_T(\Omega^{-1}S_v).
\]
Since this holds for every $m\geq1$, we have $a\geq1$.
\end{proof}

We are now ready to prove our main theorem.

\begin{theorem}\label{thm:main}
Let $A$ be a split self-injective biserial algebra and $T$ a projective-free $A$-module such that $\sHom_A(X,T)\ne0$ for every nonzero projective-free $A$-module $X$.
Then there exists a constant $C>0$ such that
\[
    \dim_k X\leq C\dim_k\sHom_A(X,T)
\]
for every projective-free $A$-module $X$.
In particular, every finite weakly simple-minded system in $\stmod A$ is simple-minded.
\end{theorem}

\begin{proof}
By the reductions in Subsection~\ref{subsec:base}, we may assume that $A$ is basic and $k$ is algebraically closed.
Since both $\dim_k X$ and $d_T(X)$ are additive on direct sums, it suffices to consider indecomposable $B$-modules, where $B=A/\soc A$.
Let $N$ be the number of vertices of the quiver $\Gamma$ constructed for $T$ in Lemma~\ref{lem:graph}.

Let $M(w)$ be a string module and $p$ the corresponding path in $\Gamma$.
By successively deleting shortest nonempty closed subpaths, we obtain a path $p'$ without repeated vertices, with label $w'$.
Each deleted cycle has length at most $N$ and, by Lemma~\ref{lem:cycle}, weight at least one.
If $t$ cycles are deleted, then $\ell(w')\leq N-1$ and
\[
    \ell(w)+1\leq N(t+1),\qquad
    d_T(M(w))\geq d_T(M(w'))+t\geq t+1,
\]
where the second inequality follows from Lemma~\ref{lem:graph}(2) and the assumption on $T$.
Hence
\[
    \dim_k M(w)\leq N d_T(M(w)).
\]

Let $X=M(u,H)$ be a band module, where $H$ is an invertible Jordan block of size $m$.
Up to cyclic permutation, we may assume that $u$ starts at a sink at $v$.
Since $H$ admits a cyclic vector, Lemma~\ref{lem:cutband} and the estimate for string modules give
\[\dim_k X+1=\dim_k M(u^m)\leq N d_T(M(u^m))\leq N\bigl(d_T(X)+d_T(S_v)\bigr)\leq N\bigl(1+d_T(S_v)\bigr)d_T(X).\]
Thus, in the basic case over an algebraically closed field, we may take
\[
    C=N\bigl(1+\max_{v\in Q_0}d_T(S_v)\bigr).
\]
This proves the first assertion of the theorem.

Finally, let $\cS$ be a finite weakly simple-minded system and put $T=\bigoplus_{S\in\cS}S$.
For every nonzero projective-free $A$-module $X$, we have
\[
    \dim_k X\leq C d_T(X)
    \leq C\Bigl(\sum_{S\in\cS}\dim_k D_S\Bigr)
    \max_{S\in\cS}\dim_{D_S}\sHom_A(X,S).
\]
Hence $\cS$ is simple-minded by Theorem~\ref{thm:quantitative}(2).
\end{proof}

\subsection{A non-self-injective string algebra}\label{sec:example}

The following example shows that self-injectivity is essential in the characterization of simple-minded systems in Theorem~\ref{thm:quantitative} and in the last assertion of Theorem~\ref{thm:main}.
For non-self-injective algebras, we use the definitions of simple-minded and weakly simple-minded systems in \cite[Definitions~2.1 and~5.3]{KL}.

\begin{example}\label{ex:string}
Let $A=k[x,y]/(x^3,xy,y^2)$.
Then $A$ is a four-dimensional local string algebra with $\soc A=kx^2\oplus ky$, and hence is not self-injective.
Put $T=A/\soc A$.
We show that
\[
    \dim_k\sHom_A(X,T)=\dim_k(X/X\rad A)
    \geq\tfrac14\dim_k X
\]
for every projective-free $A$-module $X$, although $\{T\}$ is not a simple-minded system.

Let $p:A\to T$ be the canonical epimorphism.
Since $X$ is projective-free and $A$ is local, every map $X\to A$ has image in $\rad A=xA\oplus yA$.
As $p(yA)=0$, we have
\[
    \sHom_A(X,T)\cong
    \frac{\Hom_A(X,T)}{p_*\Hom_A(X,xA)}.
\]
Multiplication by $x$ induces an isomorphism $T\to xA$, whose composition with $p$ is multiplication by $x$ on $T$.
Hence
\[
    \sHom_A(X,T)\cong
    \frac{\Hom_A(X,T)}{x\Hom_A(X,T)}.
\]
Since $\ker(x:T\to T)=\soc T$, it follows that
\[
    \begin{aligned}
        \dim_k\sHom_A(X,T)
        &=\dim_k\Hom_A(X,\soc T)\\
        &=\dim_k(X/X\rad A)
        \geq\tfrac14\dim_k X,
    \end{aligned}
\]
where the last inequality follows from $\dim_k X\leq\dim_k P(X)=4\dim_k(X/X\rad A)$.

Taking $X=T$, we obtain $\sEnd_A(T)\cong k$.
Thus $\{T\}$ is a weakly simple-minded system satisfying the above dimension estimate.

On the other hand, writing $S=A/\rad A$, we have $[A]=4[S]$ and $[T]=2[S]$. Hence $[T]$ does not generate the stable Grothendieck group $\mathbb Z/4\mathbb Z$, and therefore $\{T\}$ is not simple-minded (see \cite[Lemma~2.3(3) and Remark~2.4(1)]{KL}).
\end{example}

\section{The cardinality of simple-minded systems}\label{sec:cardinality}

To answer Question~\ref{ques:cardinality}, we first show that every member of a simple-minded system over a basic split self-injective biserial algebra is a string module for a suitable presentation of the socle quotient. We then use the endpoints of these strings to compute the cardinality of the system.

Throughout this section, let $A$ be a split self-injective biserial algebra.
By Morita equivalence and by considering the non-semisimple blocks separately, we may assume that $A$ is basic, indecomposable and non-semisimple.
Put $B=A/\soc A$ and $R=\rad B$.
Let $Q$ be the ordinary quiver of $B$ and fix a complete set $\{e_v\mid v\in Q_0\}$ of pairwise orthogonal primitive idempotents of $A$. We use the same notation for their images in $B$.

\subsection{Uniserial quotients of projective modules}

Fix $v\in Q_0$ and put $e=e_v$. Since $A$ is biserial, we can write
\[
    eR=W_1\oplus W_2,
\]
where $W_1,W_2$ are uniserial, possibly zero.
For $i=1,2$, let $\widehat W_i$ be the inverse image of $W_i$ under the canonical epimorphism $e\rad A\to eR$.
Put
\[
    U_{v,i}=eA/\widehat W_i,\qquad
    L_i=\{\bar x\in Re\mid x\in(\rad A)e,\ x\widehat W_i=0\},
\]
where $\bar x$ denotes the residue class of $x$ in $B$.
Both $U_{v,1}$ and $U_{v,2}$ are nonzero uniserial $B$-modules.

\begin{lemma}\label{lem:cardinality-quotients}
With the above notation, we have $Re=L_1\oplus L_2$, where $L_1$ and $L_2$ are uniserial left $B$-modules (possibly zero).
Moreover, for any $B$-module $X$ and $i=1,2$, there is an isomorphism
\begin{equation}\label{eq:cardinality-hom}
    \sHom_A(U_{v,i},X)\cong
    \frac{\{x\in Xe\mid xW_i=0\}}{XL_i}.
\end{equation}
\end{lemma}

\begin{proof}
Since $A$ is basic and self-injective, it is Frobenius.
Fix a Frobenius form $\lambda:A\to k$.
As $\soc A$ is annihilated by $\rad A$ on both sides, we have a well-defined pairing
\[
    Re\times eR\longrightarrow k,\qquad
    (\bar x,\bar y)\longmapsto\lambda(xy).
\]
If $\lambda(xe\rad A)=0$, then $x\rad A=0$, since $xe\rad A$ is a right ideal contained in $\ker\lambda$.
Hence $x\in(\soc A)e$.
The analogous argument on the other side shows that the pairing is nondegenerate.

Let $W$ be a right submodule of $eR$ and $\widehat W$ its inverse image.
Since $x\widehat W$ is a right ideal of $A$ and $\ker\lambda$ contains no nonzero right ideal, we have
\[
    W^\perp=\{\bar x\in Re\mid x\widehat W=0\}.
\]
In particular, $W^\perp$ is a left submodule of $Re$.
Similarly, the orthogonal complement of a left submodule of $Re$ is a right submodule of $eR$.
By the nondegeneracy of the pairing, the submodules of $L_i=W_i^\perp$ correspond bijectively to the submodules of $eR$ containing $W_i$, with inclusions reversed.
Since $eR/W_i\cong W_{3-i}$ is uniserial, so is $L_i$.
Moreover, $eR=W_1\oplus W_2$ implies $Re=L_1\oplus L_2$.

The map $f\mapsto f(e+\widehat W_i)$ gives an isomorphism
\[
    \Hom_A(U_{v,i},X)\cong\{x\in Xe\mid xW_i=0\}.
\]
Similarly, a map $U_{v,i}\to A$ is determined by an element of $Ae$ annihilating $\widehat W_i$.
Since $\widehat W_i$ contains $e\soc A$ and $A$ is split basic, such an element necessarily belongs to $(\rad A)e$.
By definition, the residue classes of these elements in $B$ form $L_i$.
Hence the maps factoring through projective modules correspond precisely to the elements of $XL_i$, yielding \eqref{eq:cardinality-hom}.
\end{proof}

We next choose a string presentation of $B$ compatible with these decompositions.

\begin{lemma}\label{lem:cardinality-presentation}
For each vertex $v$, let $W_i$ and $L_i$ $(i=1,2)$ be as in Lemma~\ref{lem:cardinality-quotients}.
There is a string presentation $B=kQ/I$ such that, at each vertex $v$, the outgoing arrows $a_1,a_2$, the incoming arrows $b_1,b_2$ and the generators $\zeta_1,\zeta_2$ of $L_1,L_2$, respectively, can be chosen so that
\[
    W_i=a_iB,\qquad b_i a_i=0,\qquad L_i=B\zeta_i
    \qquad(i=1,2).
\]
We denote missing arrows by zero.
If $b_i=0$, then $\zeta_i=0$.
Otherwise, $\zeta_i$ is a linear combination of paths parallel to $b_i$, in which the coefficient of $b_i$ is $1$.
\end{lemma}

\begin{proof}
At each vertex, choose a generator of each nonzero $W_i$ and $L_i$ lying in some $e_uRe_v$.
We denote the generators of $L_i$ by $\zeta_i$, taking $\zeta_i=0$ when $L_i=0$.
Since $e_vR=W_1\oplus W_2$ and $Re_v=L_1\oplus L_2$ at each vertex $v$, the two sets of generators give two bases of $e_uRe_v/e_uR^2e_v$ for any $u,v\in Q_0$.
Since the change of basis matrix is invertible, we can match the two bases so that each generator from the second basis has a nonzero coefficient at the corresponding generator from the first.

For a nonzero generator $\zeta_i\in e_uRe_v$, let $W$ be the summand of $e_uR$ whose generator is matched with $\zeta_i$.
Define $b_i$ to be the projection of $\zeta_i$ onto $W$ along the other summand.
By our choice of the matching, $b_i\notin WR$, and hence $b_iB=W$.
At each vertex, we index the outgoing arrows as $a_1,a_2$ so that $W_i=a_iB$.
Since $\zeta_i W_i=0$ and the above projection is right $B$-linear, we have $b_i a_i=0$.

The arrows chosen in this way form a basis of $R/R^2$.
By the relations $b_i a_i=0$, each arrow has at most one successor and at most one predecessor with nonzero product.
Thus, for each arrow $a$ and each $m\geq1$, there is at most one nonzero path of length $m$ starting with $a$.
If such a path exists, it generates the one-dimensional space $aR^{m-1}/aR^m$.
Indeed, this space cannot be zero by nilpotence of $R$.
Hence the nonzero paths starting with $a$ form a basis of $aB$.
Together with the decompositions of $e_vR$ at all vertices, this gives a path basis of $B$, so the defining ideal $I$ is generated by paths.

Finally, since $b_i$ is the projection of $\zeta_i$ onto $W=b_iB$, the difference $\zeta_i-b_i$ belongs to the other summand of $e_uR$.
Its expression in the path basis therefore contains no path starting with $b_i$.
In particular, the coefficient of $b_i$ in $\zeta_i$ is $1$.
\end{proof}

With this presentation, \eqref{eq:cardinality-hom} becomes
\begin{equation}\label{eq:endpoint-hom}
    \sHom_A(U_{v,i},X)\cong
    \frac{\ker(Xe_v\xrightarrow{\cdot a_i}X)}{X\zeta_i}.
\end{equation}

\subsection{The cardinality theorem}

Fix a simple-minded system $\cS$ in $\stmod A$ and the string presentation of $B$ in Lemma~\ref{lem:cardinality-presentation}.

For self-injective special biserial algebras over an algebraically closed field, the first assertion of the following lemma is \cite[Corollary~2.4]{CLZ}.

\begin{lemma}\label{lem:sms-strings}
Every member $X$ of $\cS$ is a string module and satisfies $\sEnd_A(X)\cong k$.
\end{lemma}

\begin{proof}
Over an arbitrary field, every indecomposable $B$-module is isomorphic to a string module or a band module \cite[Theorems~1.1 and~1.2]{CB}.
To prove the first assertion, it therefore suffices to exclude band modules.
Suppose that $X=M(u,H)\in\cS$, where $H$ is given by multiplication by $t$ on $k[t]/(f)$ for some power $f$ of an irreducible polynomial with $f(0)\ne0$.
For each $j\geq1$, let $H_j$ be given by multiplication by $t$ on $k[t]/(f^j)$ and put $X_j=M(u,H_j)$.
Thus $X_1\cong X$ and $\dim_k X_j=j\dim_k X$.

Multiplication by $f^{j-1}$ and reduction modulo $f^{j-1}$ induce short exact sequences
\[
    0\longrightarrow X\xrightarrow{i_j}X_j
    \longrightarrow X_{j-1}\longrightarrow0
    \qquad(j\geq2).
\]
These sequences are nonsplit since the $X_j$ are indecomposable.
For each $Y\in\cS$, applying $\sHom_A(-,Y)$ to the associated triangle gives an exact sequence
\[
    \sHom_A(X_{j-1},Y)\longrightarrow
    \sHom_A(X_j,Y)\longrightarrow
    \sHom_A(X,Y).
\]
By orthogonality, the last map is zero whenever $Y\ne X$.
For $Y=X$, if the last map is nonzero, there exists a map $g:X_j\to X$ such that $gi_j$ is invertible, since $\sEnd_A(X)$ is a division algebra and $\End_A(X)$ is local.
Thus $i_j$ is a split monomorphism, a contradiction.
Therefore, for every $Y\in\cS$, we have a surjection $\sHom_A(X_{j-1},Y)\twoheadrightarrow\sHom_A(X_j,Y)$.
By induction and orthogonality, we obtain
\[
    \dim_{D_Y}\sHom_A(X_j,Y)
    \leq\dim_{D_Y}\sHom_A(X,Y)\leq1.
\]
As $\dim_k X_j=j\dim_k X$, this contradicts Theorem~\ref{thm:quantitative}(3).

Now let $X=M(w)\in\cS$.
Since $\End_A(X)$ is local, we have $D_X\cong\End_A(X)/\rad\End_A(X)$.
Both $X$ and $Xa$ for each $a\in Q_1$ are left $\End_A(X)$-modules, so their dimensions over $k$ are divisible by $\dim_k D_X$.
By the construction of string modules, each letter of $w$ contributes one to the sum of the ranks of the arrow maps.
Thus
\[
    \dim_k X-\sum_{a\in Q_1}\dim_k Xa
    =(\ell(w)+1)-\ell(w)=1.
\]
It follows that $\dim_k D_X=1$, and hence $D_X\cong k$.
\end{proof}

For a string module $X=M(w)$ and a vertex $v\in Q_0$, let $m_v(X)$ be the number of endpoints of $w$ at $v$, counted with multiplicity.
Thus $m_v(S_v)=2$.
Since each internal position of $w$ is incident with two arrows and each endpoint of a nontrivial string with one, we have
\begin{equation}\label{eq:endpoint-count}
    m_v(X)=2\dim_k Xe_v-
    \sum_{i=1}^2\bigl(\dim_k Xa_i+\dim_k Xb_i\bigr),
\end{equation}
with the notation of Lemma~\ref{lem:cardinality-presentation}.

For symmetric special biserial algebras over an algebraically closed field, a related computation of stable Hom-spaces from uniserial modules was given by \cite[Proposition~2.2]{Ant07}.
The following lemma gives a lower bound on the number of endpoints under the weak generation condition.

\begin{lemma}\label{lem:endpoint-lower}
Let $T$ be a finite direct sum of string modules such that $d_T(X)>0$ for every nonzero $B$-module $X$.
Then $m_v(T)\geq2$ for every $v\in Q_0$, where $m_v$ is extended additively to direct sums of string modules.
\end{lemma}

\begin{proof}
Let $X=M(w)$ be a string module and fix $v\in Q_0$.
We use the notation of Lemma~\ref{lem:cardinality-presentation} for the incoming arrows $b_i$ at $v$ and the corresponding generators $\zeta_i$ of $L_i$. We first show that
\[
    \dim_k X\zeta_i\geq\dim_k Xb_i\qquad(i=1,2).
\]
Assume that $b_i\ne0$.
Assign degree $1$ to $b_i$ and degree $2$ to every other arrow.
This induces a grading on $X$ by assigning degree zero to the first basis vector of $M(w)$ and determining the degrees of the remaining basis vectors successively along $w$.

By Lemma~\ref{lem:cardinality-presentation}, we can write $\zeta_i=b_i+\rho$, where every path occurring in $\rho$ has degree at least two.
For each string basis vector $z$ with $zb_i\ne0$, the homogeneous component of lowest degree in $z\zeta_i$ is $zb_i$.
Since these vectors $zb_i$ are distinct string basis vectors, the corresponding vectors $z\zeta_i$ are linearly independent.
Hence $\dim_k X\zeta_i\geq\dim_k Xb_i$.

It follows from \eqref{eq:endpoint-hom} and \eqref{eq:endpoint-count} that
\[   \sum_{i=1}^2\dim_k\sHom_A(U_{v,i},X)=2\dim_k Xe_v-\sum_{i=1}^2
        \bigl(\dim_k Xa_i+\dim_k X\zeta_i\bigr)\leq m_v(X).
\]
Since $U_{v,1}$ and $U_{v,2}$ are nonzero $B$-modules, additivity and the assumption on $T$ give
\[
    2\leq d_T(U_{v,1})+d_T(U_{v,2})\leq m_v(T).
\]
\end{proof}

We now prove the cardinality theorem.

\begin{theorem}\label{thm:cardinality}
Let $A$ be a split self-injective biserial algebra and $\cS$ a finite weakly simple-minded system in $\stmod A$.
Then
\[
    |\cS|=n(A),\qquad
    \sEnd_A(X)\cong k\quad(X\in\cS).
\]
In particular, these assertions hold for every simple-minded system in $\stmod A$.
\end{theorem}

\begin{proof}
By Morita equivalence and the block decomposition, we may assume that $A$ is basic, indecomposable and non-semisimple.
By Theorem~\ref{thm:main}, $\cS$ is simple-minded.
Hence, by Lemma~\ref{lem:sms-strings}, every member $X$ of $\cS$ is a string module and satisfies $\sEnd_A(X)\cong k$.
Taking $T=\bigoplus_{X\in\cS}X$ in Lemma~\ref{lem:endpoint-lower}, we obtain
\[
    \sum_{X\in\cS}m_v(X)\geq2
    \qquad(v\in Q_0).
\]

Let $K$ be an algebraic closure of $k$.
By Lemma~\ref{lem:closure} and \eqref{eq:base-change}, the set $\cS_K=\{X_K\mid X\in\cS\}$ is a finite weakly simple-minded system in $\stmod A_K$ with $|\cS_K|=|\cS|$.
By Theorem~\ref{thm:main}, $\cS_K$ is simple-minded.

If $A_K$ is a local Nakayama algebra, then $|\cS|=|\cS_K|=1=n(A)$ by \cite[Proposition~6.2]{KL}.
Otherwise, by \cite[Corollary~2.3]{CLZ}, $\cS_K$ is a system of orthogonal stable bricks in the sense of \cite{AZ}.
The string presentation of $B_K$ extends to a stably biserial presentation of $A_K$ by lifting its arrows and choosing representatives of the additional arrows in $\soc A_K$.
Indeed, each arrow has at most one successor and at most one predecessor with product outside $\soc A_K$.
Since $m_v(X_K)=m_v(X)$ for every $X\in\cS$, we obtain from \cite[Lemma~7]{AZ} that
\[
    \sum_{X\in\cS}m_v(X)\leq2
    \qquad(v\in Q_0).
\]
Combining the two inequalities and summing over all vertices, we get
\[
    2|\cS|=\sum_{v\in Q_0}\sum_{X\in\cS}m_v(X)
    =2|Q_0|=2n(A).
\]
\end{proof}

By \cite[Theorem~3.2]{KL}, stable equivalences preserve simple-minded systems.
Hence the cardinality formula in Theorem~\ref{thm:cardinality} gives the following consequence, by the argument in \cite[Subsection~4.1]{CX}.

\begin{corollary}\label{prop:ar-conjecture}
Let $A$ be a split self-injective biserial algebra.
If an Artin algebra $\Lambda$ is stably equivalent to $A$, then $n(\Lambda)=n(A)$.
\end{corollary}


\begin{thebibliography}{VFCB98}
\bibitem[Ant07]{Ant07}
M.~A.~Antipov, \href{https://doi.org/10.1007/s10958-007-0001-0}{Invariants of the stable equivalence of symmetric special biserial algebras}, J. Math. Sci. (N.Y.) \textbf{140} (2007), 611--621.


    \bibitem[ARS95]{ARS} M.~Auslander, I.~Reiten and S.~O.~Smal{\o}, \href{https://doi.org/10.1017/CBO9780511623608}{\emph{Representation theory of Artin algebras}}, Cambridge Studies in Advanced Mathematics, vol.~36, Cambridge University Press, Cambridge, 1995.

    \bibitem[AZ19]{AZ} M.~A.~Antipov and A.~O.~Zvonareva, \href{https://doi.org/10.1007/s10958-019-04358-y}{On stably biserial algebras and the Auslander--Reiten conjecture for special biserial algebras}, J. Math. Sci. (N.Y.) \textbf{240} (2019), 375--394.

    \bibitem[Ble99]{Bleher} F.~M.~Bleher, \href{https://doi.org/10.1016/S0022-4049(97)00213-2}{Operation of automorphisms on 1-tubes}, J. Pure Appl. Algebra \textbf{138} (1999), 1--20.

    \bibitem[BR87]{BR} M.~C.~R.~Butler and C.~M.~Ringel, \href{https://doi.org/10.1080/00927878708823416}{Auslander--Reiten sequences with few middle terms and applications to string algebras}, Comm. Algebra \textbf{15} (1987), 145--179.

    \bibitem[CB18]{CB} W.~Crawley-Boevey, \href{https://doi.org/10.1090/tran/7032}{Classification of modules for infinite-dimensional string algebras}, Trans. Amer. Math. Soc. \textbf{370} (2018), 3289--3313.

    \bibitem[CD20]{CD} A.~Chan and L.~Demonet, Classifying torsion classes of gentle algebras, \href{https://arxiv.org/abs/2009.10266}{arXiv:2009.10266}.

    \bibitem[CKL15]{CKL}
A.~Chan, S.~Koenig and Y.~Liu, \href{https://doi.org/10.1016/j.jpaa.2014.07.018}{Simple-minded systems, configurations and mutations for representation-finite self-injective algebras}, J. Pure Appl. Algebra \textbf{219} (2015), 1940--1961.

    \bibitem[CLZ20]{CLZ} A.~Chan, Y.~Liu and Z.~Zhang, \href{https://doi.org/10.1016/j.jalgebra.2020.05.024}{On simple-minded systems and \(\tau\)-periodic modules of self-injective algebras}, J. Algebra \textbf{560} (2020), 416--441.

    \bibitem[CX26]{CX} P.~Chen and B.~Xing, Stable equivalence of quadratic monomial algebras, \href{https://arxiv.org/abs/2611.05889}{arXiv:2611.05889}.

    \bibitem[Dug15]{Du} A.~Dugas, \href{https://doi.org/10.1007/s10485-014-9365-8}{Torsion pairs and simple-minded systems in triangulated categories}, Appl. Categ. Structures \textbf{23} (2015), 507--526.

    \bibitem[Hap88]{Ha} D.~Happel, \href{https://doi.org/10.1017/CBO9780511629228}{\emph{Triangulated categories in the representation theory of finite dimensional algebras}}, London Mathematical Society Lecture Note Series, vol.~119, Cambridge University Press, Cambridge, 1988.

    \bibitem[HS70]{HS} M.~Harada and Y.~Sai, \href{https://doi.org/10.18910/12717}{On categories of indecomposable modules. I}, Osaka J. Math. \textbf{7} (1970), 323--344.

    \bibitem[Jin20]{Jin} H.~Jin, \href{https://doi.org/10.1016/j.aim.2020.107338}{Cohen--Macaulay differential graded modules and negative Calabi--Yau configurations}, Adv. Math. \textbf{374} (2020), 107338.

    \bibitem[KL12]{KL} S.~Koenig and Y.~Liu, \href{https://doi.org/10.1093/qmath/har009}{Simple-minded systems in stable module categories}, Q. J. Math. \textbf{63} (2012), 653--674.

    \bibitem[K{\"u}l11]{Ku} J.~K\"ulshammer, \href{https://doi.org/10.1016/j.jalgebra.2010.12.012}{Biserial algebras via subalgebras and the path algebra of \(D_4\)}, J. Algebra \textbf{331} (2011), 58--67.

    \bibitem[Pog94]{Po} Z.~Pogorza{\l}y, \href{https://doi.org/10.1080/00927879408824898}{Algebras stably equivalent to selfinjective special biserial algebras}, Comm. Algebra \textbf{22} (1994), 1127--1160.

    \bibitem[VFCB98]{VCB} R.~Vila-Freyer and W.~Crawley-Boevey, \href{https://doi.org/10.1112/S0024610798005821}{The structure of biserial algebras}, J. London Math. Soc. (2) \textbf{57} (1998), 41--54.

    \bibitem[Xi21]{Xi} C.~C.~Xi, \href{https://doi.org/10.1007/s11425-018-9519-2}{Frobenius bimodules and flat-dominant dimensions}, Sci. China Math. \textbf{64} (2021), 33--44.

    \bibitem[XZ25]{XZ} C.~C.~Xi and J.~Zhang, \href{https://doi.org/10.1016/j.jpaa.2024.107795}{Self-injective algebras under derived equivalences}, J. Pure Appl. Algebra \textbf{229} (2025), 107795.

    \bibitem[Zha24]{Z24} Z.~Zhang, \href{https://doi.org/10.1007/s40879-023-00717-x}{On simple-minded systems over domestic Brauer graph algebras}, Eur. J. Math. \textbf{10} (2024), Paper No.~1.

    \bibitem[Zha25]{ZI} Z.~Zhang, A construction of simple-minded systems over domestic Brauer graph algebras I: the 2-domestic case, \href{https://arxiv.org/abs/2509.24184}{arXiv:2509.24184}.

    \bibitem[Zha26a]{ZII} Z.~Zhang, A construction of simple-minded systems over domestic Brauer graph algebras II: the 1-domestic case, \href{https://arxiv.org/abs/2606.16085}{arXiv:2606.16085}.

    \bibitem[Zha26b]{Znote} Z.~Zhang, A note on simple-minded systems and weakly simple-minded systems over self-injective algebras, \href{https://arxiv.org/abs/2606.21881}{arXiv:2606.21881}.

\end{thebibliography}
\end{document}